\documentclass[reqno, 11pt]{article}

\usepackage{enumerate}
\usepackage{needspace}
\usepackage{latexsym}
\usepackage{amsmath}
\usepackage{amsfonts}
\usepackage{amsthm}
\usepackage{amssymb,mathtools}
\usepackage{newlfont}
\usepackage{graphics}
\usepackage{color}
\usepackage{float}
\usepackage{diagbox}
\usepackage{tocloft}
\usepackage{titlesec}
\usepackage{booktabs,array,longtable,enumitem,microtype}
\usepackage{extpfeil}
\usepackage{centernot}

\usepackage[linesnumbered,ruled,vlined]{algorithm2e}
\usepackage{url}

\usepackage[margin=1in]{geometry}

\usepackage{tabularx}
\usepackage[T1]{fontenc}
\usepackage{lmodern}
\usepackage{rotating}
\usepackage{multirow}
\usepackage{extarrows}
\usepackage[sort,compress,numbers]{natbib}
\usepackage[utf8]{inputenc}
\usepackage{xcolor}
\usepackage{listings}
\usepackage{aliascnt}
\usepackage[pagebackref,colorlinks=true,linkcolor=blue,citecolor=red,urlcolor=blue]{hyperref}
\usepackage[nameinlink,noabbrev,capitalize]{cleveref}
\numberwithin{equation}{section}

\setlist[enumerate]{label=\textup{(\roman*)},leftmargin=*}
\newtheorem{theorem}{Theorem}[section]
\newaliascnt{proposition}{theorem}

\aliascntresetthe{proposition}
\newaliascnt{lemma}{theorem}
\newtheorem{lemma}[lemma]{Lemma}
\aliascntresetthe{lemma}
\newaliascnt{corollary}{theorem}

\aliascntresetthe{corollary}

\theoremstyle{definition}
\newaliascnt{definition}{theorem}

\aliascntresetthe{definition}
\newaliascnt{remark}{theorem}

\aliascntresetthe{remark}
\newaliascnt{example}{theorem}

\aliascntresetthe{example}
\newaliascnt{conjecture}{theorem}
\newtheorem{conjecture}[conjecture]{Conjecture}
\aliascntresetthe{conjecture}
\newaliascnt{question}{theorem}

\aliascntresetthe{question}
\newaliascnt{problem}{theorem}

\aliascntresetthe{problem}
\newaliascnt{alg}{theorem}

\aliascntresetthe{alg}

\allowdisplaybreaks[4]

\SetKwInput{KwInput}{Input}                
\SetKwInput{KwOutput}{Output}              

\newcommand{\R}{\mathbb R}
\newcommand{\Z}{\mathbb Z}
\DeclareMathOperator{\vol}{vol}
\DeclareMathOperator{\conv}{conv}

\DeclareMathOperator{\stirl}{stirl}

\title{Minimum Values of Ehrhart Coefficients for Lattice Polytopes of Fixed Volume}

\author{Jinlong Tang$^{\color{blue} \ddag}$, Sihao Tao$^{\color{blue} \P}$
\\[2mm]
{\small $^{\color{blue} \ddag,\P}$ School of Mathematical Sciences,}\\[-0.8ex]
{\small Capital Normal University, Beijing, 100048, P.R.~China}\\
{\small {\color{blue} $^\ddag$} Email address: \url{jinlong\_tang@cnu.edu.cn}}\\
{\small {\color{blue} $^\P$} Email address: \url{sihao\_tao@cnu.edu.cn}}\\
}

\date{\today}

\begin{document}
\maketitle

\begin{abstract}
For a \(d\)-dimensional lattice polytope \(\mathcal P\subset\mathbb R^d\), its Ehrhart polynomial is \(L_{\mathcal P}(n)=|n\mathcal P\cap\mathbb Z^d|=\sum_{r=0}^d g_r(\mathcal P)n^r\). For each positive integer \(\nu\), we determine the minimum possible value of each coefficient \(g_r(\mathcal P)\) among all \(d\)-dimensional lattice polytopes of normalized volume \(\nu\). In particular, for \(1\le r\le d-2\), our result confirms a conjecture of Tsuchiya. 
\end{abstract}

\noindent
\begin{small}
\end{small}

\noindent
\begin{small}
\end{small}

\section{Introduction}  

Let $\mathcal P\subset\R^d$ be a full-dimensional lattice
polytope, that is, the convex hull of finitely many points
in $\Z^d$ whose affine span is $\R^d$. Ehrhart~\cite{Ehrhart}
proved that the number of lattice points in the dilate
$n\mathcal P=\{nx:x\in\mathcal P\}$ is a polynomial of
degree $d$ in the nonnegative integer $n$.
We write the \emph{Ehrhart polynomial} of $\mathcal P$ as
\[
  L_{\mathcal P}(n)
  =|n\mathcal P\cap\Z^d|
  =\sum_{r=0}^d g_r(\mathcal P)n^r.
\]
Write $\nu=d!\vol(\mathcal P)$ for the normalized volume of
$\mathcal P$, where $\vol$ denotes Euclidean volume.
The constant term is $g_0(\mathcal P)=L_{\mathcal P}(0)=1$~\cite[Corollary~3.15]{BR}, and the leading coefficient is
$g_d(\mathcal P)=\vol(\mathcal P)=\nu/d!$~\cite[Corollary~3.20]{BR}.
The coefficient $g_{d-1}(\mathcal P)$ is half the sum of the relative
volumes of the facets of $\mathcal P$~\cite[Theorem~5.6]{BR}.
A \emph{facet} is a $(d-1)$-dimensional face. Its relative volume
is measured with respect to the lattice in its affine hull.

For fixed dimension $d\ge2$ and normalized volume $\nu$, we seek
sharp bounds on the coefficients $g_r(\mathcal P)$ with
$1\le r\le d-1$.
Let $f_d(z)=\prod_{j=0}^{d-1}(z-j)$ be the falling factorial
of degree $d$. For $i\in\Z$, set
\begin{equation}\label{eq:weights}
  C^d_{r,i}=[z^r]f_d(z+i),
\end{equation}
where $[z^r]$ denotes the coefficient of $z^r$. Writing
$\stirl(d,r)=[z^r]f_d(z)$ for the signed Stirling numbers of
the first kind, we have
\[
 C^d_{r,d-1}=(-1)^{d-r}\stirl(d,r),\qquad
 C^d_{r,d}=(-1)^{d-r}\stirl(d+1,r+1).
\]
For $d\ge3$ and $1\le r\le d-1$, define
\[
  M_{r,d}=\min_{1\le i\le d-2}C^d_{r,i}.
\]
In this notation, the lower bound of Henk and
Tagami~\cite[Theorem~1.1]{HT} and the upper bound of Betke and
McMullen~\cite[Theorem~6]{BM} for $g_{r}(\mathcal P)$ can be written as
\begin{equation}\label{eq:HT}
  C^d_{r,d}+(\nu-1)M_{r,d}
  \le d!\,g_r(\mathcal P)
  \le C^d_{r,d}+(\nu-1)C^d_{r,d-1}.
\end{equation}
Let $e_1,\ldots,e_d$ denote the standard basis vectors of $\R^d$.
For each positive integer $\nu$, the lattice simplex
$\conv\{0,e_1,\ldots,e_{d-1},\nu e_d\}$ attains the upper bound
in \eqref{eq:HT} simultaneously for all $1\le r\le d-1$
(see Henk and Tagami~\cite{HT}).

Henk and Tagami~\cite[Corollary~1.2]{HT} proved that the lower
bound in \eqref{eq:HT} is sharp for every volume when
$r\in\{1,2,d-2\}$. For $d\ge6$, Tsuchiya~\cite[Theorems~1.3 and~1.5]{Tsuchiya}
established the same result for $r=3$ and for
$3\le r\le d-3$ with $d-r$ even.

The lower bound in \eqref{eq:HT}, however, is not sharp in general
(see Tsuchiya~\cite[Theorem~2.1]{Tsuchiya}).
To obtain a sharper bound, Tsuchiya proposed restricting the range
of indices in the definition of $M_{r,d}$. More precisely, write
$m=\lfloor \frac d2\rfloor$ throughout the paper and, for $d\ge3$ and
$1\le r\le d-2$, define
\[
  N_{r,d}=\min_{m\le i\le d-2}C^d_{r,i}.
\]
Since $M_{r,d}\le N_{r,d}$, replacing $M_{r,d}$ by $N_{r,d}$
in \eqref{eq:HT} yields a potentially stronger lower bound.
Tsuchiya~\cite[Conjecture~2.6]{Tsuchiya} proposed the following
conjecture.

\begin{conjecture}\label{conj-Tsu}
Let $\mathcal P\subset\R^d$ be a full-dimensional lattice
polytope of normalized volume $\nu$, where $d\ge3$.
Then, for $r=1,\ldots,d-2$,
\[
d!\,g_r(\mathcal P)\ge C^d_{r,d}+(\nu-1)N_{r,d},
\]
and the bounds are best possible for any volume.
\end{conjecture}

For $d\ge7$, Tsuchiya~\cite[Theorem~2.1]{Tsuchiya} proved the
conjecture for $r=d-3$ and showed that $M_{d-3,d}<N_{d-3,d}$,
giving a strict improvement whenever $\nu>1$.
He also verified the conjecture computationally for all $d\le1000$
(see the discussion following~\cite[Proposition~2.7]{Tsuchiya}).

Our main theorem confirms \cref{conj-Tsu} and also determines
the minimum of $g_{d-1}(\mathcal P)$ for each normalized volume.

\begin{theorem}\label{thm:main}
Let $\mathcal P\subset\R^d$ be a full-dimensional lattice polytope
of normalized volume $\nu$, where $d\ge2$. For $1\le r\le d-2$, we have
\begin{equation}\label{eq:main}
 d!\,g_r(\mathcal P)\ge C^d_{r,d}+(\nu-1)N_{r,d}.
\end{equation}
Moreover,
\begin{equation}\label{eq:surface}
 2(d-1)!\,g_{d-1}(\mathcal P)\ge
 \begin{cases}
 d+2,&\text{if both $d$ and $\nu$ are even},\\
 d+1,&\text{otherwise}.
 \end{cases}
\end{equation}
For each $1\le r\le d-1$, the lower bound for $g_r(\mathcal P)$
is best possible for every positive integer $\nu$.
\end{theorem}

The lower bound~\eqref{eq:surface} for $g_{d-1}(\mathcal P)$ can be established by a direct argument. To prove \eqref{eq:main}, we handle two cases according
to the parity of $d-r$. When $d-r$ is even, the desired
inequality follows directly from the symmetry of the
coefficients $C^d_{r,i}$. This case was treated by
Tsuchiya~\cite[Corollary~2.5]{Tsuchiya}, and we include a proof
for completeness.
The case where $d-r$ is odd is more delicate and accounts
for most of the work in this paper. We reduce the odd case to bounding the decrease between
any two terms of the sequence $C^d_{r,d-m},\ldots,C^d_{r,d-1}$.
Our approach is based on the relation between these
coefficients and the derivatives of the falling factorial.

The paper is organized as follows. In \cref{sec:delta}, we introduce the Ehrhart $\delta$-vector and use its properties to derive the lower bounds and reduce the odd case to \cref{prop:pair}.
In \cref{sec:gaps}, we study the gaps between consecutive
zeros of derivatives of the falling factorial. Finally, in
\cref{sec:comparison}, we use the results of the preceding
section to compare the coefficients $C^d_{r,i}$ and establish
\cref{prop:pair}, thereby completing the proof of \cref{thm:main}.

\section{Lower bounds for the Ehrhart coefficients}\label{sec:delta}

To prove the two bounds in \cref{thm:main}, we first express
the coefficients of $L_{\mathcal P}$ in terms of the
\emph{Ehrhart $\delta$-vector} $(\delta_0,\ldots,\delta_d)$
of $\mathcal P$, defined by
\begin{equation}\label{eq:series}
 \sum_{n=0}^{\infty} L_{\mathcal P}(n)z^n
 =\frac{\delta_0+\delta_1z+\cdots+\delta_dz^d}{(1-z)^{d+1}}.
\end{equation}
The numerator is called the \emph{$\delta$-polynomial} of $\mathcal P$.

A comparison of the constant terms in \eqref{eq:series} yields $\delta_0=1$,
and Stanley's nonnegativity theorem~\cite[Theorem~2.1]{Stanley}
implies that $\delta_j\in\Z_{\ge0}$ for $1\le j\le d$. We next extract the coefficient
of $z^n$ in \eqref{eq:series} and compare the leading coefficients
in $n$ to obtain
\[
 L_{\mathcal P}(n)=\sum_{j=0}^{d}\delta_j\binom{n+d-j}{d},
 \qquad \sum_{j=0}^{d}\delta_j=\nu.
\]
Since $d!\binom{n+d-j}{d}=f_d(n+d-j)$, we take the coefficient
of $n^r$ and use \eqref{eq:weights} and $\delta_0=1$ to obtain
\begin{equation}\label{eq:linear}
 d!\,g_r(\mathcal P)-C^d_{r,d}
 =\sum_{j=1}^{d}\delta_j C^d_{r,d-j}.
\end{equation}

To study \eqref{eq:main}, fix $d\ge3$ and $1\le r\le d-2$.
Since $\sum_{j=1}^d\delta_j=\nu-1$, \eqref{eq:linear} shows
that \eqref{eq:main} is equivalent to
\[
 \sum_{j=1}^{d}\delta_j\bigl(C^d_{r,d-j}-N_{r,d}\bigr)\ge0.
\]
Since $\delta_j\ge0$, this inequality holds whenever
$C^d_{r,i}\ge N_{r,d}$ for all $0\le i\le d-1$.
Replacing $z$ by $z+d-2$ in the identity
$f_d(z+1)-f_d(z)=df_{d-1}(z)$ and comparing the coefficients
of $z^r$, we obtain
\[
  C^d_{r,d-1}-C^d_{r,d-2}
  =d[z^r]\prod_{j=0}^{d-2}(z+j)>0.
\]
Thus, by the definition of $N_{r,d}$, we have 
$
  \min_{m\le i\le d-1}C^d_{r,i}=N_{r,d}.
$

By~\cite[Lemma~2.2(i)]{HT}, we have
\begin{equation}\label{eq:symmetry}
  C^d_{r,d-1-i}=(-1)^{d-r}C^d_{r,i}
  \qquad(0\le i\le d-1).
\end{equation}
If $d-r$ is even, then for $0\le i<m$, we have
$d-1-i\ge m$, and hence
$
  C^d_{r,i}=C^d_{r,d-1-i}\ge N_{r,d}.
$
This proves \eqref{eq:main} when $d-r$ is even.

To handle the case where $d-r$ is odd, we need the following inequality, due to Stapledon~\cite[Remark~1.2]{Stapledon} and Tsuchiya~\cite{Tsuchiya}:
\begin{equation}\label{eq:hibi}
 \sum_{j=1}^{k}\delta_j\ge\sum_{j=1}^{k}\delta_{d+1-j}
 \qquad(1\le k\le m).
\end{equation}

We now derive a sharp lower bound for the sum in \eqref{eq:linear}
using only $\delta_j\ge0$ and \eqref{eq:hibi}.

\begin{theorem}\label{thm:delta}
Suppose that $1\le r\le d-2$ and $d-r$ is odd. The largest
constant $B$ for which
\[
 \sum_{j=1}^{d}\delta_j C^d_{r,d-j}\ge B\sum_{j=1}^{d}\delta_j
\]
holds for every nonnegative real vector $(\delta_1,\ldots,\delta_d)$
satisfying \eqref{eq:hibi} is
\begin{equation}\label{eq:B}
 B_{r,d}=\min\left\{N_{r,d},\
 \min_{d-m\le i\le j\le d-1}\frac{C^d_{r,j}-C^d_{r,i}}{2}\right\}.
\end{equation}
In particular, $d!\,g_r(\mathcal P)\ge C^d_{r,d}+(\nu-1)B_{r,d}$.
\end{theorem}

\begin{proof}
For $x\in\R^d$, write
\[
  D_k(x)=\sum_{j=1}^k(x_j-x_{d+1-j})\quad(1\le k\le m),
  \qquad
  \Phi(x)=\sum_{j=1}^d x_j C^d_{r,d-j}.
\]
The largest admissible $B$ is then the minimum of $\Phi$ on
\[
  \mathcal K=\left\{x\in\R_{\ge0}^d:
  \sum_{j=1}^d x_j=1,\quad D_k(x)\ge0\ \text{for }1\le k\le m
  \right\}.
\]

We claim that $\mathcal K$ is the convex hull of the vectors
\[
  e_a \quad (1\le a\le d-m), \qquad
  v_{a,b}=\tfrac12(e_a+e_{d+1-b})
  \quad (1\le a\le b\le m).
\]
Indeed, for $1\le k\le m$, we have
\[
  D_k(e_a)=
  \begin{cases}
    0,&k<a,\\
    1,&k\ge a,
  \end{cases}
  \qquad
  D_k(v_{a,b})=
  \begin{cases}
    \tfrac12,&a\le k<b,\\
    0,&\text{otherwise}.
  \end{cases}
\]
Thus all these vectors belong to $\mathcal K$, as does their
convex hull.

Conversely, fix $x\in\mathcal K$. For $b=1,\ldots,m$ in turn,
we pair $x_{d+1-b}$ with portions of $x_1,\ldots,x_b$.
Let $u_a$ denote the unused portion of $x_a$, initially
$u_a=x_a$ for $1\le a\le d-m$. At step $b$, set $t=x_{d+1-b}$
and perform the following updates for $a=1,\ldots,b$ in order.
\[
  h_{a,b}=\min\{u_a,t\},\qquad
  u_a\gets u_a-h_{a,b},\qquad
  t\gets t-h_{a,b}.
\]
We show by induction that $t=0$ at the end of each step.
Assume that this holds for every step $s<b$. Each such step
has used exactly $x_{d+1-s}$ from the first $s$ coordinates.
Thus, at the start of step $b$, we have
\[
  \sum_{a=1}^b u_a
  =\sum_{a=1}^b x_a-\sum_{s=1}^{b-1}x_{d+1-s}
  =x_{d+1-b}+D_b(x)\ge x_{d+1-b},
\]
where the sum over $s$ is empty for $b=1$. Hence the updates
reduce $t$ to zero by the end of step $b$, completing the induction.
It follows that $\sum_{a=1}^b h_{a,b}=x_{d+1-b}$ for each $b$.
After all $m$ steps, we obtain
\[
  x=\sum_{a=1}^{d-m}u_a e_a
    +\sum_{b=1}^m\sum_{a=1}^b 2h_{a,b}v_{a,b}.
\]
When $d=2m+1$, the middle coordinate remains unpaired, so
$u_{m+1}=x_{m+1}$. All coefficients are nonnegative, and
summing coordinates on both sides shows that they sum to one.
This proves the claim.

By linearity, the minimum of $\Phi$ on $\mathcal K$ is attained
at one of the displayed generators. For the first family,
\[
  \min_{1\le a\le d-m}\Phi(e_a)
  =\min_{m\le j\le d-1}C^d_{r,j}=N_{r,d}.
\]
For the second family, since $d-r$ is odd, \eqref{eq:symmetry} gives
\[
  \Phi(v_{a,b})
  =\frac{C^d_{r,d-a}+C^d_{r,b-1}}{2}
  =\frac{C^d_{r,d-a}-C^d_{r,d-b}}{2}.
\]
The substitution $i=d-b$ and $j=d-a$ maps the pairs
$1\le a\le b\le m$ bijectively onto the pairs
$d-m\le i\le j\le d-1$. Taking the minimum over both families
yields \eqref{eq:B}.

Finally, by applying the resulting bound to $(\delta_1,\ldots,\delta_d)$ and using \eqref{eq:linear} together with $\sum_{j=1}^d\delta_j=\nu-1$, we prove the last assertion.
\end{proof}

For odd $d-r$, \cref{thm:delta} reduces the proof of
\eqref{eq:main} to showing that $B_{r,d}=N_{r,d}$.
By \eqref{eq:B}, this equality is equivalent to the inequality
in the following theorem, which we prove in \cref{sec:comparison}.
\begin{theorem}\label{prop:pair}
For $1\le r\le d-2$ with $d-r$ odd, we have
\[
 C^d_{r,j}-C^d_{r,i}\ge 2N_{r,d}
 \qquad(d-m\le i\le j\le d-1).
\]
Consequently, $B_{r,d}=N_{r,d}$.
\end{theorem}

Assuming \cref{prop:pair}, we can now complete the proof of
\cref{thm:main}.

\begin{proof}[Proof of \cref{thm:main}]
We first prove \eqref{eq:main}. Fix $d\ge3$ and $1\le r\le d-2$.
If $d-r$ is even, we have seen that $C^d_{r,i}\ge N_{r,d}$
for $0\le i\le d-1$. Since \(\delta_j\ge 0\) for all \(j\), \eqref{eq:linear} implies
\[
  d!\,g_r(\mathcal P)-C^d_{r,d}
  \ge N_{r,d}\sum_{j=1}^d\delta_j=(\nu-1)N_{r,d}.
\]
If $d-r$ is odd, \cref{prop:pair} gives $B_{r,d}=N_{r,d}$,
so the same bound follows from \cref{thm:delta}.

To prove sharpness in both cases, choose $m\le i\le d-2$
such that $C^d_{r,i}=N_{r,d}$ and set $k=d-i$.
By \eqref{eq:linear}, it suffices to construct a
$d$-dimensional lattice polytope $\mathcal P$ with
$\delta$-polynomial $1+(\nu-1)z^k$.
Since $2\le k\le d-m=\lfloor(d+1)/2\rfloor$, such a polytope
exists for every integer $\nu\ge2$ by the construction of
Higashitani~\cite[Theorem~2.1]{Higashitani}
(see also Tsuchiya~\cite[Lemma~1.1]{Tsuchiya}).
For $\nu=1$, we take the standard unimodular simplex.
In either case, $\mathcal P$ has normalized volume
$\sum_{j=0}^d\delta_j=\nu$, and \eqref{eq:linear} yields
\[
  d!\,g_r(\mathcal P)
  =C^d_{r,d}+(\nu-1)C^d_{r,d-k}
  =C^d_{r,d}+(\nu-1)N_{r,d}.
\]

It remains to prove \eqref{eq:surface} and its sharpness.
Let $\mathcal P\subset\R^d$ be a full-dimensional lattice
polytope of normalized volume $\nu$, where $d\ge2$.
The normalized volume of a facet is $(d-1)!$ times its relative
volume. By the lattice surface area formula~\cite[Theorem~5.6]{BR},
the sum of these normalized volumes is $2(d-1)!\,g_{d-1}(\mathcal P)$.
Since $\mathcal P$ has at least $d+1$ facets and each summand
is a positive integer (see also Beck et al.~\cite[Theorem~3.5]{BDDLPS}
and Henk and Tagami~\cite{HT}), we have
$$
  2(d-1)!\,g_{d-1}(\mathcal P)\ge d+1.
$$

Observe that the coefficient of $z^{d-1}$ in $f_d(z+d-j)$ equals the sum of the constant terms of its linear factors. Consequently,
$
  C^d_{d-1,d-j}=\sum_{i=0}^{d-1}(d-j-i)
  =\frac{d}{2}(d+1-2j).
$
Substituting this expression into \eqref{eq:linear} and using
$\delta_0=1$ and $\sum_{j=0}^d\delta_j=\nu$, we obtain
\[
  2(d-1)!\,g_{d-1}(\mathcal P)
  =\sum_{j=0}^{d}(d+1-2j)\delta_j
  \equiv(d+1)\nu\pmod{2}.
\]
If both $d$ and $\nu$ are even, the left-hand side is even
and hence at least $d+2$. This proves \eqref{eq:surface}.

To attain the bound for any positive integer $\nu$, we consider the lattice simplex
\[
 \mathcal P_\nu=\conv\{0,e_1,\ldots,e_{d-1},v\},\qquad
 v=\sum_{i=1}^{d-1}(-1)^i e_i+\nu e_d.
\]
Clearly, $d!\vol(\mathcal P_\nu)=\nu$. Let $F_0,\ldots,F_d$
be the facets opposite $0,e_1,\ldots,e_{d-1},v$, respectively,
and let $b_i$ denote the normalized volume of $F_i$.

For each $0\le i\le d$, let $A_i$ be the $d\times(d-1)$ matrix
whose columns are the edge vectors of $F_i$ from a common vertex.
Let $A_i^{(j)}$ be the matrix obtained by deleting the $j$th row
of $A_i$. The volume formula for lattice simplices
(see~\cite[Proposition~9.2(2)]{ELT})
gives
$
  b_i=\gcd_{1\le j\le d}\bigl|\det A_i^{(j)}\bigr|.
$
Taking the origin as the common vertex for $F_1,\ldots,F_d$
and $v$ for $F_0$, we obtain
\[
 b_1=\cdots=b_d=1,\qquad
 b_0=\gcd\left(\nu,1-\sum_{i=1}^{d-1}(-1)^i\right)
 =\begin{cases}
  2,&\text{if both $d$ and $\nu$ are even},\\
  1,&\text{otherwise}.
 \end{cases}
\]
Consequently,
\[
 2(d-1)!\,g_{d-1}(\mathcal P_\nu)
 =\sum_{i=0}^{d}b_i
 =\begin{cases}
  d+2,&\text{if both $d$ and $\nu$ are even},\\
  d+1,&\text{otherwise}.
 \end{cases}
\]
This completes the proof.
\end{proof}

\section{Gaps between consecutive zeros}\label{sec:gaps}

By \eqref{eq:weights} and Taylor's formula, the coefficients
in \cref{prop:pair} can be expressed as polynomial values:
\[
 C^d_{r,i}=\frac{1}{r!}f_d^{(r)}(i),
\]
where $f_d^{(r)}$ denotes the $r$th derivative of $f_d$,
with $f_d^{(0)}=f_d$.
In this section, rather than fixing the dimension $d$, we fix
the degree $q=d-r=2\ell+1\ge3$ of $f_d^{(r)}$.
For each $r\in\mathbb Z_{\ge0}$, we set $d=q+r$ and
$a=\frac{d-1}{2}$, and define the monic polynomial
\[
 P_r(x)=\frac{q!}{d!}f_d^{(r)}(a+x).
\]
By differentiating the symmetry identity
$f_d(a-x)=(-1)^df_d(a+x)$ $r$ times, we see that $P_r$ is odd.
The product formula for $f_q$ and the coefficient identity
above give, respectively,
\begin{equation}\label{eq:center}
 P_0(x)=\prod_{j=-\ell}^{\ell}(x-j),\qquad
 C^d_{r,i}=\binom dq P_r(i-a).
\end{equation}
By repeated applications of Rolle's theorem, all zeros of
$P_r$ are real and simple, and for $r\ge1$ they lie in $(-a,a)$.
By \eqref{eq:center}, we reduce the proof of \cref{prop:pair}
to a comparison of the values of $P_r$ on $\Z-a$.
For the comparison in \cref{sec:comparison}, we will need two
properties of the zeros of $P_r$: the gaps between consecutive
zeros exceed one, and these gaps increase strictly from the
origin outwards. 

The first property is a consequence of a theorem of Marcel
Riesz~\cite{Stoyanoff}, which states that for a polynomial
of degree at least four with distinct real zeros, the minimum
distance between consecutive zeros strictly increases under
differentiation; see also Farmer and Rhoades~\cite[Theorem~2.1.1]{FR}.
Since the zeros of $f_d$ are equally spaced with unit spacing,
this property holds for every positive integer $r$.

The second property was established for $r=1$ by
B\'alint~\cite{Balint} in his proof of a conjecture
of Erd\H{o}s. He proved that if a polynomial has simple, equally
spaced real zeros, the gaps between consecutive zeros of its
derivative increase strictly from the center of symmetry outwards.
Since the zeros of the derivative are in general no longer equally
spaced, his theorem cannot be applied successively to higher
derivatives. 

We will extend the definition of $P_r$ to real $r\ge0$
and show that for every $r>0$,
$P_r$ has simple real zeros whose consecutive gaps exceed
one and increase strictly from the origin outwards.
By the product formula for $f_d$, we have
\[
 (a+z)f_d(a+z-1)+(a+1-z)f_d(a+z)=0.
\]
For an integer $r\ge1$, we differentiate this identity $r$ times and get
\[
\begin{aligned}
 (a+z)f_d^{(r)}(a+z-1)+(a+1-z)f_d^{(r)}(a+z)
 =r\left(f_d^{(r-1)}(a+z)-f_d^{(r-1)}(a+z-1)\right).
\end{aligned}
\]
By the fundamental theorem of calculus and the definition
of $P_r$, we obtain
\begin{equation}\label{eq:quad}
 (a+z)P_r(z-1)+(a+1-z)P_r(z)=r\int_0^1P_r(z-t)\,dt.
\end{equation}
For $r=0$, \eqref{eq:quad} follows directly from the
identity for $f_d$ above.

Consider the linear operator
\[
 \mathcal L_r[p](z)
 =(a+z)p(z-1)+(a+1-z)p(z)-r\int_0^1p(z-t)\,dt.
\]
For real $r\ge0$, we set $a=\frac{q+r-1}{2}$ and define $P_r$ to be
the monic polynomial of degree $q$ satisfying $\mathcal L_r[P_r]\equiv0$.
For $0\le k\le q$, a direct expansion gives
\[
 \mathcal L_r[z^k]
 =(q-k)z^k+\sum_{j=0}^{k-1}b_{k,j}(r)z^j,
 \qquad b_{k,j}(r)\in\mathbb R[r].
\]
Let $P_r(z)=\sum_{k=0}^q c_k(r)z^k$ with $c_q(r)=1$.
Then $\mathcal L_r[P_r]=0$ if and only if
\[
 c_k(r)=-\frac{1}{q-k}\sum_{j=k+1}^q b_{j,k}(r)c_j(r),
 \qquad k=q-1,\ldots,0.
\]
This recurrence uniquely determines each $c_k(r)$ as a
polynomial in $r$. For nonnegative integers $r$, the two definitions of
$P_r$ agree by uniqueness. For even $k$,
the polynomial $c_k(r)$ vanishes at every nonnegative integer $r$ and
hence vanishes identically. Thus $P_r$ is odd for all
real $r\ge0$.

We first establish an integral inequality for odd
polynomials with simple real zeros.

\begin{lemma}\label{lem:three}
Let $S$ be a monic odd polynomial of degree $2\ell+1$ with
simple real zeros, and let $0=v_0<v_1<\cdots<v_\ell$ be its
nonnegative zeros. Suppose that $1<v_1-v_0\le v_2-v_1\le\cdots\le v_\ell-v_{\ell-1}$.
Set
\[
 I_j=\int_0^1\frac{S(v_j-t)}{S(v_j-1)}\,dt
 \qquad(0\le j\le\ell).
\]
If $v_i-v_{i-1}=v_{i+1}-v_i$ for some $1\le i<\ell$,
then we have $2I_i<I_{i-1}+I_{i+1}$.
\end{lemma}

\begin{proof}
Fix an integer $1\le i<\ell$ such that
$v_i-v_{i-1}=v_{i+1}-v_i$, and set
\[
 h=v_i-v_{i-1}=v_{i+1}-v_i,\qquad
 F_j(t)=\frac{S(v_j-t)}{S(v_j-1)}
 \quad(0\le j\le\ell).
\]
Since $S$ is odd and $v_j-v_{j-1}>1$ for $1\le j\le\ell$,
$S$ has no zeros in any of the intervals $[v_j-1,v_j)$.
Hence $F_j(t)>0$ for $0<t\le1$.
By $v_{i\pm1}=v_i\pm h$, we have
\[
 \frac{F_{i-1}(t)F_{i+1}(t)}{F_i(t)^2}
 =\frac{R(v_i-t)}{R(v_i-1)},
 \qquad
 R(z)=\frac{S(z-h)S(z+h)}{S(z)^2}.
\]
It suffices to show that $R$ is positive and strictly
increasing on $[v_i-1,v_i)$. Indeed, for $0<t<1$ this implies
\[
 F_i(t)<\sqrt{F_{i-1}(t)F_{i+1}(t)}
 \le\frac{F_{i-1}(t)+F_{i+1}(t)}{2},
\]
and integration yields the desired inequality.

Set $v_{-j}=-v_j$ for $1\le j\le\ell$. Since
$S(z)=\prod_{j=-\ell}^{\ell}(z-v_j)$, we have
\[
\begin{aligned}
 R(z)
 &=\frac{(v_\ell+h)^2-z^2}{v_\ell^2-z^2}
 \prod_{j=-\ell}^{\ell-1}
 \frac{(z-v_j-h)(z-v_{j+1}+h)}
 {(z-v_j)(z-v_{j+1})}\\
 &=\frac{(v_\ell+h)^2-z^2}{v_\ell^2-z^2}
 \prod_{j=-\ell}^{\ell-1}
 \left(1+\frac{h(v_{j+1}-v_j-h)}
 {(z-v_j)(z-v_{j+1})}\right).
\end{aligned}
\]
Since $0<v_i-1$ and $v_i\le v_\ell$, the factor
$\frac{(v_\ell+h)^2-z^2}{v_\ell^2-z^2}$ is positive and
strictly increasing on $[v_i-1,v_i)$. It remains to examine the factors in the product.
For $-\ell\le j<\ell$, set
\[
 A_j(z)=\frac{(z-v_j-h)(z-v_{j+1}+h)}
 {(z-v_j)(z-v_{j+1})}=1+\frac{h(v_{j+1}-v_j-h)}
 {(z-v_j)(z-v_{j+1})}.
\]
If $v_{j+1}-v_j=h$, then $A_j(z)=1$.
If $v_{j+1}-v_j<h$, the monotonicity of the gaps from
the origin outwards implies that $v_{j+1}\le v_{i-1}$.
Since $v_{j+1}-v_j>1$, we have
\[
 v_j<v_{j+1}<v_j+h<v_{j+1}+h-1\le v_{i-1}+h-1=v_i-1.
\]
Thus $A_j(z)$ is positive and strictly increasing on
$[v_i-1,v_i)$.
It remains to consider the case $v_{j+1}-v_j>h$.
Since $v_{-j}-v_{-j-1}=v_{j+1}-v_j$, such differences
occur in pairs indexed by $j$ and $-j-1$ with $j\ge0$.
For each such pair, we have $v_j\ge v_{i+1}$. Set
$c=h(v_{j+1}-v_j-h)>0$. By $v_{-j}=-v_j$, we have
\[
 A_j(z)A_{-j-1}(z)
 =1+\frac{2c(v_jv_{j+1}+z^2)+c^2}
 {(v_j^2-z^2)(v_{j+1}^2-z^2)},
\]
which is positive and strictly increasing on $[v_i-1,v_i)$.
It follows that $\prod_{j=-\ell}^{\ell-1}A_j(z)$ is positive
and nondecreasing on $[v_i-1,v_i)$. Consequently, $R(z)$
is positive and strictly increasing on this interval.
This completes the proof.
\end{proof}

We now combine \eqref{eq:quad} with \cref{lem:three}
to establish the gap inequalities of $P_{r}$ for all real $r>0$.

\begin{theorem}\label{thm:gaps}
For every real $r>0$, $P_r$ has $q$ distinct real zeros.
If $0=x_0<x_1<\cdots<x_\ell$ are its nonnegative zeros,
then the gaps $h_i=x_i-x_{i-1}$ satisfy
\[
 1<h_1<\cdots<h_\ell.
\]
\end{theorem}

\begin{proof}
Let $E$ be the set of all real $r>0$ for which the conclusion of
the theorem holds. By the theorems of Riesz and B\'alint
applied to $f_{q+1}$, we have $1\in E$.

Since the coefficients of $P_r$ depend continuously on $r$,
its simple real zeros remain real and simple under a
sufficiently small change of $r\in E$.
The strict inequalities between the gaps also persist
by continuity. Hence $E$ is open in $(0,\infty)$.

To show that $E$ is closed in $(0,\infty)$, let
$(r_n)_{n\ge1}$ be a sequence in $E$ converging to $r>0$.
For each $n$, denote the nonnegative zeros of $P_{r_n}$ by
$0=x_{0,n}<x_{1,n}<\cdots<x_{\ell,n}$.
By continuity of the zeros of a polynomial with respect
to its coefficients, the limits
$x_i=\lim_{n\to\infty}x_{i,n}$ exist, and
$0,\pm x_1,\ldots,\pm x_\ell$ are the zeros of $P_r$,
counted with multiplicity. Moreover, the inequalities
\[
 1<x_{1,n}-x_{0,n}<\cdots<x_{\ell,n}-x_{\ell-1,n}
\]
imply that
\[
 1\le x_1-x_0\le\cdots\le x_\ell-x_{\ell-1}.
\]
Thus all zeros of $P_r$ are real and distinct.

Suppose that $x_1=1$. Since $P_r(0)=P_r(1)=0$,
we obtain from \eqref{eq:quad} with $z=1$ that
\[
 r\int_0^1 P_r(1-t)\,dt=0.
\]
However, $P_r$ has constant nonzero sign on $(0,1)$,
a contradiction. Hence $x_1>1$.

Suppose now that $x_i-x_{i-1}=x_{i+1}-x_i$ for some
$1\le i<\ell$. Since the distance between any two consecutive zeros of
$P_r$ exceeds one, we have $P_r(x_j-1)\ne0$ for
$0\le j\le\ell$. It follows from \eqref{eq:quad} that
\[
 I_j:=\int_0^1\frac{P_r(x_j-t)}{P_r(x_j-1)}\,dt
 =\frac{a+x_j}{r}.
\]
Since $2x_i=x_{i-1}+x_{i+1}$, we obtain
$2I_i=I_{i-1}+I_{i+1}$, which contradicts \cref{lem:three}
with $S=P_r$. Therefore,
\[
 1<x_1-x_0<\cdots<x_\ell-x_{\ell-1}.
\]
Thus $r\in E$, and $E$ is closed in $(0,\infty)$.

Since $E$ is nonempty and both open and closed in
$(0,\infty)$, we conclude that $E=(0,\infty)$. This completes the proof.
\end{proof}
Let $p_n(x)=\prod_{j=-n}^{n}(x-j)$. The polynomial $P_2$
is a constant multiple of $p_{\ell+1}''$, so \cref{thm:gaps} establishes the second-difference
inequality conjectured by Lorch for the positive zeros
of $p_n''$, with strict inequality~\cite[Section~5, (21)]{Lorch}.

\section{Comparison of polynomial values}\label{sec:comparison}

Throughout this section, fix integers $d$ and $r$ with
$1\le r\le d-2$ and $q=d-r=2\ell+1$.
Set $a=\frac{d-1}{2}$ and $\Lambda=\Z-a$, and denote the
nonnegative zeros of $P_r$ by $0=x_0<x_1<\cdots<x_\ell$.
Since $P_r$ is monic and odd, we have
\[
 P_r(z)=z\prod_{k=1}^{\ell}(z^2-x_k^2).
\]
In particular, $P_r$ is negative on $(x_{\ell-1},x_\ell)$
and strictly increasing on $[x_\ell,\infty)$.

By \cref{thm:gaps}, we have $x_\ell-x_{\ell-1}>1$ and hence
$\Lambda\cap(x_{\ell-1},x_\ell)\ne\varnothing$.
For every $y$ in this intersection, the inequalities
$0<y<x_\ell<a$ imply that $d-m\le a+y\le d-2$.
It follows from \eqref{eq:center} that
\[
 N_{r,d}\le C^d_{r,a+y}=\binom dq P_r(y)<0.
\]

Recall that \cref{prop:pair} asserts that
\[
 C^d_{r,j}-C^d_{r,i}\ge2N_{r,d}
 \qquad(d-m\le i\le j\le d-1).
\]
Fix such integers $i,j$ and set $x=i-a>0$.
If $x\ge x_\ell$, then $C^d_{r,j}-C^d_{r,i}\ge0>2N_{r,d}$
by the monotonicity of $P_r$ on $[x_\ell,\infty)$.
We may therefore assume that $x<x_\ell$.
Since $C^d_{r,j}\ge N_{r,d}$, it suffices
to show that $C^d_{r,i}\le-N_{r,d}$.
This is immediate if $P_r(x)\le0$.
Since $P_r$ is negative on $(x_{\ell-1},x_\ell)$, it is
therefore sufficient to establish the following assertion: for every
$x\in\Lambda\cap(0,x_{\ell-1})$ with $P_r(x)>0$,
there exists $y\in\Lambda\cap(x_{\ell-1},x_\ell)$ such that
\begin{equation}\label{eq:target}
 P_r(x)\le-P_r(y).
\end{equation}
Since $x_{\ell-1}=0$ for $q=3$, we only need to consider $q\ge5$.

To establish \eqref{eq:target}, we first prove a comparison
lemma for odd polynomials with simple real zeros.

\begin{lemma}\label{lem:interpolation}
Let $S$ be a monic odd polynomial of degree $2\ell+1$ with
simple real zeros, and let $0=v_0<v_1<\cdots<v_\ell$ be its
nonnegative zeros. Suppose that
\[
 v_1-v_0\le v_2-v_1\le\cdots\le v_\ell-v_{\ell-1}.
\]
Let $X$ be the piecewise linear function on $[0,\ell]$ obtained
by joining the points $(j,v_j)$ in order. Then the function
\[
 u\mapsto\frac{S(X(u))}{P_0(u)}
\]
is positive and nondecreasing on $(0,\ell)\setminus\Z$.
\end{lemma}

\begin{proof}
By the product formulas for $S$ and $P_0$, we have
\[
 \frac{S(X(u))}{P_0(u)}
 =\frac{X(u)}{u}\prod_{j=1}^{\ell}
 \frac{X(u)^2-X(j)^2}{u^2-j^2}.
\]
The assumption on the successive differences of the $v_j$
implies that $X$ is strictly increasing and convex.
Since $X(0)=0$, the function $u\mapsto \frac{X(u)}{u}$ is positive
and nondecreasing on $(0,\ell]$.
Set $H(s)=X(\sqrt{s})^2$ for $0\le s\le\ell^2$.
For $0<s<\ell^2$ with $\sqrt{s}\notin\Z$, we have
\[
 H'(s)=\frac{X(\sqrt{s})}{\sqrt{s}}X'(\sqrt{s}).
\]
Both factors on the right-hand side are positive and
nondecreasing in $s$. Since $H$ is continuous, it is
strictly increasing and convex on $[0,\ell^2]$.
Consequently, for each $1\le j\le\ell$, the divided difference
\[
 \frac{X(u)^2-X(j)^2}{u^2-j^2}
 =\frac{H(u^2)-H(j^2)}{u^2-j^2}
\]
is positive and nondecreasing in $u$.
This proves the lemma.
\end{proof}

The following lemma gives a lattice-point comparison for
a general class of monic odd polynomials of degree at least
seven. By \cref{thm:gaps}, it applies to $P_r$ and yields
\eqref{eq:target} for $q\ge7$. The case $q=5$ requires
a separate argument.

\begin{lemma}\label{lem:grid}
Let $S$ be as in \cref{lem:interpolation}, with $\ell\ge3$
and $v_1\ge1$. For every $x\in(0,v_{\ell-1})$ with $S(x)>0$,
there exists $y\in(x+\Z)\cap(v_{\ell-1},v_\ell)$ such that
$S(x)\le-S(y)$.
\end{lemma}

\begin{proof}
Let $k$ be the number of zeros of $S$ in $(x,v_{\ell-1}]$.
Obviously, $1\le k\le\ell-1$. Moreover, since $S(x)>0$
and $S$ is negative on $(v_{\ell-1},v_\ell)$, the simplicity
of the zeros implies that $k$ is odd.
By the definition of $k$, we have
$v_{\ell-1-k}<x<v_{\ell-k}$. Let $X$ be as in \cref{lem:interpolation}. We can write $x=X(\ell-1-k+p)$ with $0<p<1$.

Since $k=1$ for $\ell=3$ and $k\le\ell-1$ for $\ell\ge4$,
we have $k+4\le2\ell-1$. Define
\[
 R_i=\prod_{j=-1}^{i+4}
 \left|\frac{p-i+j}{t+j}\right|
 \quad(i\ge1),\qquad
 G(t)=\frac1{5!}\prod_{j=-1}^{5}|t+j|.
\]
For $0<t<1$, we have
$\ell-1-k+p<\ell-1+t$ and
$X(\ell-1+t)\in(v_{\ell-1},v_\ell)$.
Moreover, since $k$ is odd,
$P_0(\ell-1-k+p)>0>P_0(\ell-1+t)$.
Together with $S(x)>0>S(X(\ell-1+t))$,
\cref{lem:interpolation} gives
\[
\begin{aligned}
 \frac{S(x)}{-S(X(\ell-1+t))}
 \le\frac{|P_0(\ell-1-k+p)|}{|P_0(\ell-1+t)|}
 =\prod_{j=-1}^{2\ell-1}
 \left|\frac{p-k+j}{t+j}\right|
 \le \prod_{j=-1}^{k+4}
 \left|\frac{p-k+j}{t+j}\right|=R_k.
\end{aligned}
\]
Indeed, each factor with $j\ge k+5$ lies in $(0,1)$.
For $2\le i\le k$, we have
\[
 \frac{R_i}{R_{i-1}}
 =\frac{i+1-p}{i+4+t}
 \le\frac{i+1}{i+4}\le\frac{i-1}{i}.
\]
It follows that $R_k\le \frac{R_1}{k}=\frac{G(p-1)}{kG(t)}$, and hence
\[
 \frac{S(x)}{-S(X(\ell-1+t))}
 \le\frac{G(p-1)}{kG(t)}.
\]

Set $w=\frac{G(p-1)}{k}$. It suffices to find $t\in(0,1)$ such that
$X(\ell-1+t)\in x+\Z$ and $G(t)\ge w$.
Since $(1+p)(2+p)(3+p)(4+p)<5!$, we have
\[
 w\le p(2-p)(1-p)\le1-p.
\]
Moreover, since $(3+p)(4+p)\le12+8p$, we obtain
\[
 \frac{kw}{p}
 =\frac{(1-p^2)(4-p^2)(3+p)(4+p)}{120}
 \le\frac{12+8p-12p^2}{30}\le\frac49.
\]
In particular, $0<w<\frac12$.

We claim that $G(t)\ge w$ for $w\le t\le1-\frac{1}{4}w$.
The function $G$ is log-concave on $(0,1)$, since
\[
 G(t)=\frac{t(1-t)}{5!}\prod_{j=1}^{5}(t+j).
\]
It therefore suffices to show that $G(w)\ge w$ and
$G(1-\frac14 w)\ge w$. The functions
\[
 \frac{G(s)}{s}
 =\frac{1-s}{5!}\prod_{j=1}^{5}(s+j),\qquad
 \frac{G(1-\frac14 s)}{s}
 =\frac{1-\frac14 s}{4\cdot5!}\prod_{j=1}^{5}(j+1-\frac14 s)
\]
extend to positive log-concave functions on $[0,\frac12]$.
Both functions are at least one at the endpoints
$s=0$ and $s=\frac12$. Hence both functions
are at least one at $s=w$, which proves the claim.

Set $h=v_\ell-v_{\ell-1}$. It remains to show that the interval
\[
 I=\left[v_{\ell-1}+hw,\ v_\ell-\frac14hw\right]
\]
contains a point of $x+\Z$.
This holds whenever $|I|\ge1$. Suppose that $|I|<1$.
We claim that $x+k\in I$.
Since all slopes of $X$ lie between $1$ and $h$, we have
\[
 k-p\le v_{\ell-1}-x=X(\ell-1)-X(\ell-1-k+p)\le h(k-p).
\]
It follows from $w\le1-p$ and $h\ge1$ that
\[
 x+k\le v_{\ell-1}+p\le v_\ell-\frac14hw.
\]
On the other hand, since
$p\ge\frac94kw\ge w+\frac54kw$, we obtain
\[
 v_{\ell-1}+hw-x
 \le h(k-p+w)
 \le kh\left(1-\frac54w\right)
 =k|I|<k.
\]
Thus $x+k\in I$, as desired. This completes the proof.
\end{proof}

The assumption $\ell\ge3$ in \cref{lem:grid} cannot be omitted.
Consider the polynomial
$S(x)=x(x^2-\frac{13}{8})(x^2-\frac{53}{8})$.
Its positive zeros $v_1=\sqrt{\frac{13}{8}}$ and $v_2=\sqrt{\frac{53}{8}}$
satisfy $1<v_1<v_2-v_1$. However,
\[
 S\left(\frac12\right)=\frac{561}{128},\qquad
 S\left(\frac32\right)=-\frac{525}{128},\qquad
 S\left(\frac52\right)=-\frac{555}{128}.
\]
Since $(\frac12+\Z)\cap(v_1,v_2)=\{\frac32,\frac52\}$,
the assertion of \cref{lem:grid} fails for $x=\frac{1}{2}$.
This counterexample shows that the conclusion of
\cref{lem:grid} can fail for a general monic odd quintic,
even under the same assumptions on its zeros. For $P_r$, we use an additional relation between its
coefficients and zeros to establish the required
comparison when $q=5$.

\begin{lemma}\label{lem:five}
Suppose that $q=5$. Then there exists
$y\in\Lambda\cap(x_1,x_2)$ such that
$P_r(x)\le-P_r(y)$ for every $x\in(0,x_1)$.
\end{lemma}

\begin{proof}
Set $\lambda=\sqrt{\frac{d+1}{6}}$.
Since 
$$P_r(z)=z(z^2-x_1^2)(z^2-x_2^2)=z^5-(x_{1}^{2}+x_{2}^{2})z^3+x_{1}^{2}x_{2}^{2}z,$$
 comparison of
the coefficients of $z^3$ on the two sides of \eqref{eq:quad}
gives
\[
 x_1^2+x_2^2
 =\frac{5(d+1)}{6}=5\lambda^2.
\]
Since both $P_r(\lambda t)$ and $\lambda^5P_0(t)$ are odd and their coefficients of
$t^5$ and $t^3$ agree, there exists a constant $c$ such that
\[
 P_r(\lambda t)-\lambda^5P_0(t)=ct.
\]
Since $P_0(1)=0$, this identity at $t=1$
gives $c=P_r(\lambda)$. We therefore obtain
\[
 P_r(\lambda t)=\lambda^5P_0(t)+tP_r(\lambda).
\]
By \cref{thm:gaps}, we have $x_2-x_1>x_1$, so
$x_2>2x_1$. Together with $x_1^2+x_2^2=5\lambda^2$,
this yields $x_1<\lambda<x_2$. Then $P_r(\lambda)=\lambda(\lambda^2-x_1^2)(\lambda^2-x_2^2)<0$ and hence the identity above yields
\[
 P_r(\lambda t)<\lambda^5P_0(t)
 \qquad(t>0).
\]

For $0\le u\le1$, we have
\[
 P_0(u)=u(1-u^2)(4-u^2)
 \le\min\{1+u,2-u\}\le\frac32.
\]
Indeed, the first inequality follows from
\[
 u(1-u)(4-u^2)\le4u(1-u)\le1, \quad
  u(1+u)(1-u)(2+u)
 \le\left(\frac{u(1+u)+(1-u)(2+u)}2\right)^2=1.
\]
On the other hand, for $u>0$ with
$\frac32\le u^2\le\frac72$, we have
\[
 -P_0(u)
 =u\left(\frac94-\left(u^2-\frac52\right)^2\right)
 \ge\frac54\sqrt{\frac32}>\frac32.
\]
Now let $0<x<x_1$ and set $u=\frac{x}{\lambda}$. Since
$x_1<\lambda$, we have $0<u<1$, and hence
\[
 P_r(x)<\lambda^5P_0(u)\le\frac32\lambda^5.
\]
Thus it suffices to find a positive $y\in\Lambda$ such that
$\frac32\le\frac{y^2}{\lambda^2}\le\frac72$.
Indeed, such a point satisfies
$x_1<\lambda<y<2\lambda<x_2$, and the preceding
estimates give
\[
 P_r(x)<\frac32\lambda^5<-P_r(y)
 \qquad(0<x<x_1).
\]

The required inequalities are
equivalent to $d+1\le4y^2\le\frac73(d+1)$. Set
\[
 y=\max\{z\in\Lambda:12z^2\le7(d+1)\}.
\]
$\Lambda$ is either $\Z$ or
$\Z+\frac12$. In the former case, we take $z_0=2$,
and in the latter, we take $z_0=\frac32$. In either case,
$z_0\in\Lambda$ and
\[
 12z_0^2\le48<49\le7(d+1).
\]
By the definition of $y$, we therefore have $y\ge z_0\ge\frac32$. Together with the maximality of $y$, we obtain
\[
 7(d+1)<12(y+1)^2
 =28y^2+12-8y(2y-3)\le28y^2+12.
\]
Hence $4y^2-(d+1)>-\frac{12}{7}$. Since $y\in\Lambda=\Z-\frac{d-1}{2}$, we have
$2y\in2\Z+(d+1)$. Hence
\[
 4y^2\equiv(d+1)^2\equiv d+1\pmod2.
\]
Since $4y^2-(d+1)$ is an even integer greater than $-12/7$,
we have $d+1\le4y^2$. This completes the proof.
\end{proof}

\begin{proof}[Proof of \cref{prop:pair}]
By the reduction at the beginning of this section, it
suffices to establish \eqref{eq:target} for $q\ge5$. Fix
$x\in\Lambda\cap(0,x_{\ell-1})$ with $P_r(x)>0$.
If $q=5$, \cref{lem:five} directly provides
$y\in\Lambda\cap(x_1,x_2)$ satisfying \eqref{eq:target}.
If $q\ge7$, \cref{thm:gaps} shows that $P_r$ satisfies
the hypotheses of \cref{lem:grid}, with $v_j=x_j$.
The lemma then gives
$y\in(x+\Z)\cap(x_{\ell-1},x_\ell)$ such that
$P_r(x)\le-P_r(y)$. Since $x\in\Lambda$, we have
$x+\Z=\Lambda$, and hence $y\in\Lambda$.
This establishes \eqref{eq:target} in both cases, so the reduction above
proves the asserted inequality. Finally, \eqref{eq:B}
yields $B_{r,d}=N_{r,d}$.
\end{proof}


\medskip
\noindent\textbf{Declaration of AI assistance.}
During the preparation of this manuscript, the authors used ChatGPT to assist in exploring possible approaches, checking technical details, and improving the exposition. All mathematical arguments, computations, proofs, and results were independently verified by the authors. The authors take full responsibility for the content of this manuscript.

\end{document}